\documentclass[11pt]{amsart}
\usepackage{lmodern}
\usepackage{amsmath,amssymb,amsthm,mathtools}
\usepackage[margin=1.08in]{geometry}
\usepackage{microtype}

\usepackage{color}
\usepackage[colorlinks=true,urlcolor=blue,linkcolor=blue,citecolor=blue]{hyperref}
\usepackage[utf8]{inputenc}

\allowdisplaybreaks[2]
\newtheorem{theorem}{Theorem}
\newtheorem{lemma}[theorem]{Lemma}
\newtheorem{proposition}[theorem]{Proposition}

\newtheorem{definition}[theorem]{Definition}
\theoremstyle{remark}
\newtheorem{remark}[theorem]{Remark}
\newcommand{\R}{\mathbb R}
\newcommand{\C}{\mathbb C}
\newcommand{\hh}{\mathbb H}
\newcommand{\fall}[2]{#1^{\underline{#2}}}
\newcommand{\Pp}{\mathcal P}
\newcommand{\M}{\mathcal M}

\newcommand{\Ima}{\operatorname{Im}}
\newcommand{\rect}{\boxplus_n^{\alpha}}
\newcommand{\bfa}{\mathbf{a} }
\newcommand{\bfb}{\mathbf{b} }
\newcommand{\bfz}{\mathbf{z} }

\newcommand{\sfe}{\mathsf{e}}

\author{Daniel Perales}
\address{School of Mathematics and Statistical Sciences, University of Texas Rio Grande Valley, Brownsville TX 78500, USA}
\email{daniel.peralesanaya@utrgv.edu}

\title[Rectangular convolution preserves nonnegative roots]{The generalized finite free rectangular convolution preserves polynomials with all nonnegative roots}
\date{}

\begin{document}

\begin{abstract}
For every degree $n$ and every real parameter $\alpha>-1$, we prove the conjecture that the generalized finite free rectangular convolution $\boxplus_n^\alpha$ preserves nonnegative real roots. The proof uses real stable polynomials. One key step is to use classical Jacobi polynomials and polarization to construct a stable multivariate weighted matching polynomial, a result that might be of independent interest. 
\end{abstract}

\maketitle

\section{Introduction}
Together with the additive and multiplicative free convolutions, the rectangular convolution is one of the most widely studied polynomial convolutions in finite free probability. Finite rectangular additive convolution extends the asymmetric additive
convolution of Marcus, Spielman, and Srivastava~\cite{MSS}. It was introduced by Gribinski and Marcus~\cite{GM} as an expected characteristic polynomial representation for squared singular values of randomly rotated rectangular matrix sums. They proved some preservation of nonnegative roots, and bounds on the largest root that allowed to construct biregular Ramanujan graphs~\cite{GM2021}. Since then, many other properties have been studied, most notably: rectangular \(R\)-transform and a central limit theorem  \cite{Gribinski2024}; finite rectangular cumulants \cite{Cuenca2026}; rectangular compression, fractional convolution powers, and Appell polynomials \cite{Campbell2026}; rectangular heat flow as convolution with scaled Laguerre polynomials \cite{CM2026}; and related Laguerre limits under repeated differentiation and rectangular operator methods \cite{COR2024,CJ}. Further applications include the low-temperature freezing of squared singular values~\cite{Xu2026} and the real-rootedness of the Narayana transformation~\cite{MW2026}.

For $n\geq 1$, let $\Pp_n(\R_{\geq0})$ denote the monic polynomials of degree
$n$ with all non-negative roots. Write
\[
 p(x)=\prod_{i=1}^n(x-a_i)
 =\sum_{k=0}^n(-1)^k \sfe_k(\mathbf a)x^{n-k},\qquad
 q(x)=\prod_{i=1}^n(x-b_i)=\sum_{k=0}^n(-1)^k \sfe_k(\mathbf b)x^{n-k},
\]
where $\sfe_k(\mathbf a)$ is the elementary symmetric function of the vector $\bfa=(a_1,\dots,a_n)$ of roots of $p$, and similarly for $\sfe_k(\mathbf b)$. Note that we use the convention that $\sfe_0(\bfa)=\sfe_0(\bfb)=1$. For a real number $\beta$ and a nonnegative integer $k$, we denote by $\fall \beta k=\beta(\beta-1)\cdots(\beta-k+1),$ the falling factorial, with the assumption that $\fall \beta 0:=1$.

\begin{definition}
The generalized rectangular finite free additive convolution of
$p$ and $q$, with parameter $\alpha>-1$, is the degree $n$ polynomial $p\rect q$ given by
\begin{equation}\label{eq:def}
[p\rect q](x)=\sum_{k=0}^n(-1)^k x^{n-k} 
 \sum_{i+j=k}\frac{\fall n k\fall{(n+\alpha)}k }{
 \fall n i\fall n j\fall{(n+\alpha)}i\fall{(n+\alpha)}j}\sfe_i(\bfa)\sfe_j(\bfb) .
\end{equation}    
\end{definition}

This convolution was conjectured by Gribinski \cite{GribinskiTalk} to preserve non-negative real roots for all $\alpha>-1$, see also 
\cite[Conjecture 3.13]{CMP} and \cite[Section 3.2]{CJ}.

The preservation of positive roots was known in some particular cases.
\begin{itemize}
\item For $\alpha=0$ this is the asymmetric additive convolution of
Marcus, Spielman and Srivastava \cite[Theorem 3.1]{MSS}.
\item For $\alpha=1,2,3\dots$, this is the rectangular convolution of Gribinski and Marcus
\cite[Definition 2.1, Theorem 2.3]{GM}.
\item For $\alpha=-1/2$, real root preservation follows from a simple fact using even polynomials \cite[Corollary 3.14]{CMP}.
\end{itemize}

The main goal of this note is to prove the conjecture in full generality.

\begin{theorem}\label{thm:main}
For every integer $n\geq1$ and every real $\alpha>-1$,
\[
 p,q\in\Pp_n(\R_{\geq0})\quad\Longrightarrow\quad
 p\rect q\in\Pp_n(\R_{\geq0}).
\]
\end{theorem}

Our proof heavily relies on the theory of real stable polynomials. This is not a surprise, since this is the same approach used to prove the cases $\alpha=0,1,2,3\dots$.  In fact, our approach also uses the fact that polarization preserves real stability, a key step in the proofs of \cite[Theorem 3.1]{MSS} and \cite[Theorem 2.3]{GM}. In their proof, however, the polarization groups have sizes $n$ and $n+\alpha$, which restricts the method to work only for integer $\alpha$. Here we use a weighted matching kernel and reduce its stability to a Jacobi polynomial of degree $r$, which
is then polarized in two groups of integer sizes $r$ and $s$ satisfying $r+s\leq n$. The real parameter $\beta=n+\alpha$ enters only the coefficients of that polynomial, not the number of polarization variables. A simultaneous symmetrization of variables and parameters, based on convexity under a
common directional derivative and the random-swap construction of \cite[Lemma 3.5]{MSS4},  completes the proof.

\section{Preliminary identities and stability facts}

For integers $1\leq r\leq s$ and a real $\beta>r+s-1$, we will use the notation
\begin{equation}\label{eq:J}
 J^{r,s}_\beta(x):=\sum_{k=0}^r(-1)^k
 \frac{\fall rk\fall sk}{k!\fall \beta k}x^{r-k}.
\end{equation}
This polynomial is just a simple transformation of a well-known classical Jacobi polynomial. In particular, we know that $J^{r,s}_\beta$ has simple roots, and all are contained in $(0,1)$. See for instance, \cite[Section 5.2]{MMP}, where this polynomial can be identified precisely as
\begin{equation}\label{eq:Jhyper}
J^{r,s}_\beta(x)=\mathcal{H}_{r}{\left[\genfrac..{0pt}{1}{s/r}{\beta/r}\right]} (x)=(-1)^r\frac{\fall s r}{\fall \beta r}
 {}_2F_1\left(\begin{matrix}-r,\ \beta-r+1\\s-r+1\end{matrix};x\right)=\frac{r!}{\fall \beta r}P_r^{(\beta-r-s,\,s-r)}(2x-1).
\end{equation}

Furthermore, the Chu--Vandermonde identity (see \cite[Eq.~15.4.24]{DLMF}) asserts that 
\begin{equation}\label{eq:CV}
J^{r,s}_\beta(1)=\sum_{k=0}^r(-1)^k
 \frac{\fall rk\fall sk}{k!\fall \beta k}=(-1)^r\frac{\fall s r}{\fall \beta r}
\frac{\fall{(s+r-1-\beta)}r}{\fall {s} r}= \frac{\fall \beta{r+s}}{\fall \beta r\fall \beta s},
\end{equation}
which are precisely the weights appearing in the formula defining the rectangular convolution. For non-negative integers $r,s$ and any real $\beta>r+s-1$ we fix the notation

\begin{equation}\label{eq:not.coeff}
\mathfrak{j}^{r,s}_\beta:= \frac{\fall \beta{r+s}}{\fall \beta r\fall \beta s},
\end{equation}

Setting $\beta=n+\alpha$, the coefficient formula \eqref{eq:def} becomes
\begin{equation}\label{eq:convW}
[p\rect q](x)=\sum_{k=0}^n(-1)^k x^{n-k} 
 \sum_{i+j=k}
 \mathfrak{j}^{i,j}_n \mathfrak{j}^{i,j}_\beta \sfe_i(\bfa)\sfe_j(\bfb) .
\end{equation}

\subsection{Stable polynomials}

Let $\hh=\{z\in\C:\Ima z>0\}$. A polynomial is called \emph{stable} if
it has no zeros when all of its variables lie in $\hh$, and \emph{real stable}
if, in addition, its coefficients are real. In one variable real stability is equivalent to real-rootedness. In this note, we will mostly use basic facts of stable polynomials which can be found in \cite{Wagner}.
Recall that the following operations preserve real stability: permutation, positive scaling, diagonalization, differentiation, and specialization to areal variable, see \cite[Lemma 2.4]{Wagner}. We will also use that if $P(x_1,\dots,x_n)$ is real stable then $P(x,\ldots,x)$ is real-rooted.

A non-trivial fact that we will use is that polarization preserves stability \cite[Theorems 1.1 and 2.1]{BBII}. More specifically, we can apply this result twice to show that if $f(z,w)=\sum_{i=0}^r\sum_{j=0}^s c_{ij}z^iw^j$ is stable, then
\begin{equation*}
 \sum_{i=0}^r\sum_{j=0}^s c_{ij}
 \frac{\sfe_i(z_1,\ldots,z_r)}{\binom ri}
 \frac{\sfe_j(w_1,\ldots,w_s)}{\binom sj}
\end{equation*}
is stable. Notice that the latter polynomial can be characterized as the unique polynomial that is multiaffine and symmetric separately in the two groups of variables and whose diagonal specialization is $f(z,w)$. Note that polarization also played a key role in \cite[Theorem 2.6]{GM} to prove the conjecture for integer values of $\alpha$. 

We will also require later that if two stable polynomials $f,g$ share the same directional derivative, then any convex combination of them is also stable. This result does not seem to be explicitly stated before in the literature, but its proof follows from standard methods in stable polynomials.

\begin{lemma}[Convexity under a common directional derivative]\label{lem:convex}
Let $f,g\in\C[z_1,\ldots,z_n]$ be stable. If for some non-negative real numbers $w_1,\dots, w_n$, it holds 
$$h:=\sum_{i=1}^{n}w_i\partial_{z_i} f= \sum_{i=1}^{n}w_i\partial_{z_i} g \not\equiv0, $$
then the convex combination $\lambda f+(1-\lambda)g$ is stable for every $\lambda\in [0,1]$.
\end{lemma}

\begin{proof}
Fix $\mathbf z\in\hh^k$. Let $f_i(t)=f(z_1,\dots,z_{i-1},t,z_{i+1},\dots,z_n)$ the univariate polynomial obtained after fixing all but the $i$-th coordinate. Since $f$ is stable, then the roots $\lambda_1,\dots,\lambda_d$ of $f_i$ have all non-positive imaginary part. Thus
\begin{equation*}
 \Ima\frac{\partial_{z_i}f(\mathbf z)}{f(\mathbf z)}=\Ima\frac{f'_i(z_i)}{f_i(z_i)}
 =-\sum_{\ell=1}^{d}\frac{\Ima(z_i-\lambda_\ell)}{|z_i-\lambda_\ell|^2}\leq 0,
\end{equation*}
and summing over $i$ with the weights $w_i$ gives
\[
 \Ima\frac{h(\mathbf z)}{f(\mathbf z)}=
 \Ima\frac{\sum_{i=1}^{k}w_i\partial_{z_i} f(\mathbf z)}{f(\mathbf z)}
 =\sum_{i=1}^{k}w_i
 \Ima\frac{\partial_{z_i}f(\mathbf z)}{f(\mathbf z)}<0.
\]Notice that if the degree of $f_i$ is $d=0$, then the partial derivative vanishes and the imaginary part is zero, and the condition $h\not\equiv0$ guarantees that the inequality above is strict.

Taking reciprocals we get that $\Ima\frac{f(\mathbf z)}{h(\mathbf z)}>0$, and similarly we can show that $\Ima\frac{g(\mathbf z)}{h(\mathbf z)}>0$.  Consequently
\[
 \Ima\frac{\lambda f(\mathbf z)+(1-\lambda)g(\mathbf z)}{h(\mathbf z)}>0.
\]
In particular $[\lambda f+(1-\lambda)g](\mathbf z)\ne0$. Since $\mathbf z\in\hh^k$ was arbitrary, $\lambda f+(1-\lambda)g$ is stable. 
\end{proof}

\section{Two results on real stable polynomials}

In this section we will prove two results on real stable polynomials. First we define a new type of multivariate matching polynomial and show that it is real stable. Then we show that partial symmetrization of multiaffine stable polynomials, with simultaneous exchanges of a complex variable and a real parameter, preserves stability. The proof of our main result will follow from using both results and diagonalizing the resulting polynomial.

\subsection{A weighted matching kernel}
For a subset $V\subseteq [n]:=\{1,\dots,n\}$, let $\M(V)$ be the set of matchings of the complete undirected graph on $V$, including the empty matching. Thus a matching $M$ is a collection of pairwise disjoint unordered pairs $\{i,j\}\subset V$. We denote by $|M|$ the number of pairs in $M$ and by $M^C$ the subset of elements in $V$ that do not belong to any pair of $M$. 

\begin{theorem}[Stability of the matching kernel]\label{thm:Hstable}
For every finite set $V$, real $\beta>|V|-1$, and $a_i,b_i\geq0$, the polynomial
\begin{equation}\label{eq:H}
 H_{\beta,V}(\mathbf z;\mathbf a,\mathbf b):=
 \sum_{M\in\M(V)}\frac{(-1)^{|M|}}{\fall \beta{|M|}}
 \prod_{\{i,j\}\in M}(a_i b_j+a_j b_i)
 \prod_{k\in M^C}z_k
\end{equation}
is real stable in $\mathbf z$.
\end{theorem}

\begin{remark}
The polynomial $H_{\beta,V}$ can be understood as a multivariate generalization of the classical matching polynomial of Heilmann and Lieb
\cite{HL}. Multivariate matching polynomials and their stability properties have been studied before, see for instance \cite[Theorem 3.1]{LR} and \cite[Theorem 8.9]{BBII}. The main distinction of $H_{\beta,V}$ is that it contains a factor $\frac{1}{\fall \beta{|M|}}$ that depends on the whole matching, and not only on its pairs. 
\end{remark}

We say that a vertex $i\in V$ is mixed, if $a_i,b_i$ are both positive. The proof of Theorem \ref{thm:Hstable} proceeds by induction on the size of $V$ and the number of mixed vertices. We record the base case in a separate lemma. This is the case where for each $i\in V$ at most one of $a_i,b_i$ is positive.

\begin{remark}\label{rem:jointly.affine}
Think of $H_{\beta,V}(\mathbf z;\mathbf a,\mathbf b)$ as a multivariate polynomial in the $3n$ variables $\mathbf z,\mathbf a,\mathbf b$, notice that only indices in $V$ are used.  Since every fixed vertex $i$ either belongs to a pair in a matching $M$ or to $M^C$, then every monomial of $H_{\beta,V}$ has exactly one of $a_i,b_i,$ or $z_i$. In particular we may express it as
$$H_{\beta,V}=z_i K + a_i L_a+ b_i L_b,$$
where $K,L_a,L_b$ do not depend on $a_i,b_i,$ nor $z_i$. Furthermore $K=H_{\beta,V\setminus\{i\}}$. 

In particular, if $a_i=b_i=0$, then we have that $H_{\beta,V}= z_i\, H_{\beta,V\setminus\{i\}}$, so $H_{\beta,V}$ is stable if and only if $H_{\beta,V\setminus\{i\}}$ is stable. Therefore, we only need to prove Theorem \ref{thm:Hstable} in the case when at least one of $a_i$ or $b_i$ is positive for each $i\in V$.  
\end{remark}

Now we focus on the case where for each $i\in V$, exactly one of $a_i,b_i$ is positive, and the other is 0. 

\begin{lemma}[Stability with disjoint supports]\label{lem:disjoint}
For $V\subset[n]$ let $\beta>|V|-1$, and $a_i,b_i\geq0$. Assume that $A:=\{i\in V :a_i>0\}$ and $B:=\{j\in V :b_j>0\}$ form a partition of $V$, where we allow empty sets. Then $H_{\beta,V}$ in \eqref{eq:H} is real stable in $\mathbf z$.
\end{lemma}

\begin{proof}
Denote $r=|A|$, $s=|B|$. If one part is empty, then only the term associated to the empty matching survives, and we get $H_{\beta,V}(\bfz)=\prod_{k\in V}z_k$, which is real stable.
Otherwise, by symmetry under interchanging $\mathbf a$ and $\mathbf b$,
we may suppose $1\leq r\leq s$.  

Notice that the edges with nonzero weight must join
$A$ to $B$. In this case, the weight of an edge $\{i,j\}$ with $i\in A$, $j\in B$ is $a_i b_j$. Let us denote by $\M(A,B)$ the set of matchings where every edge joins $A$ to $B$, we also canonicaly orient the edges $(i,j)$ of $M\in\M(A,B)$ so that $i\in A$ and $j\in B$.

For $i\in A$ put $y_i:=z_i/a_i$, and for $i\in B$ put $w_i:=z_i/b_i$,
Then, we have that
\begin{align*}
 H_{\beta,V}(\bfz)&=\sum_{M\in\M(A,B)}\frac{(-1)^{|M|}}{\fall \beta{|M|}}\prod_{(i,j)\in M}a_ib_j
 \prod_{k\in M^C\cap A}a_ky_k\prod_{\ell\in M^C\cap B} b_\ell w_\ell\\
 &=\prod_{i\in A}a_i \prod_{j \in B}b_j \sum_{M\in\M(A,B)} \frac{(-1)^{|M|}}{\fall \beta{|M|}} \prod_{k\in M^C\cap A}y_k\prod_{\ell\in M^C\cap B} w_\ell.
\end{align*}

Notice that this new polynomial $K$, obtained after removing the (positive) leading factor $\prod_{i\in A}a_i \prod_{j \in B}b_j$, is the separate polarization of $h(y,w):=w^{s-r}J^{r,s}_{\beta}(yw)$. Indeed, $K$ is multiaffine and symmetric separately in the $r$
variables indexed by $A$ and in the $s$ variables indexed by $B$.
Identify $y_i=y$ for $i\in A$ and $w_j=w$ for $j\in B$. There are $\binom r\ell\binom s\ell\ell!$ matchings of size $\ell$. The resulting bivariate polynomial is
$$
\sum_{\ell=0}^r
 \frac{(-1)^\ell\binom r\ell\binom s\ell\ell!}{\fall \beta\ell}
 y^{r-\ell}w^{s-\ell}=w^{s-r}J^{r,s}_{\beta}(yw).
$$
To conclude, notice that $\beta>|V|-1= r+s-1$, so we are in the range where the Jacobi polynomial $J^{r,s}_{\beta}$ from \eqref{eq:J} has all positive roots. Consequently $J^{r,s}_{\beta}(yw)$ is real stable (see for instance \cite[Lemma 2.5]{GM}). Multiplying by $w^{s-r}$ preserves stability, so $w^{s-r}J^{r,s}_{\beta}(yw)$ is real stable. Polarizing $y$ and then $w$ yields that $K$ is real stable. Since positive scaling each variable preserves stability, we conclude that $H_{\beta,V}(\bfz)$ is real stable.
\end{proof}

We are now ready to prove the result in full generality.

\begin{proof}[Proof of Theorem \ref{thm:Hstable}]
We proceed by induction on $v=|V|$ and, for each $v$, we also do induction on the number of mixed vertices $i$ for which $a_i b_i>0$. The cases $v=0,1$ are
immediate, and the case of zero mixed vertices follows from
Lemma~\ref{lem:disjoint} and Remark~\ref{rem:jointly.affine}.

Fix $\beta>v-1$ and a mixed vertex $i$. Let $H_a,H_b$
denote the polynomials obtained from $H_{\beta,V}$ by replacing $(a_i,b_i)$ by $(a_i+b_i,0)$ and $(0,a_i+b_i)$, respectively, with all other data unchanged. Notice that $H_a$ and $H_b$ have one fewer mixed vertex than $H_{\beta,V}$, so they are stable by induction. By Remark \ref{rem:jointly.affine}, we may write $H_a$ and $H_b$ concretely as
\begin{equation}\label{eq:delete}
 H_a=z_i K+(a_i+b_i)L_a,\qquad H_b=z_i K+(a_i+b_i)L_b,
\end{equation}

and in particular $\partial_{z_i}H_a=\partial_{z_i}H_b= K=H_{\beta,V\setminus\{i\}} \not\equiv 0$. We may also write $H_{\beta,V}$ as a convex combination of $H_a$ and $H_b$: 
\begin{equation}\label{eq:mix}
 H_{\beta,V}=\frac{a_i}{a_i+b_i}H_a+\frac{b_i}{a_i+b_i}H_b.
\end{equation}
By Lemma \ref{lem:convex} we can conclude that $H_{\beta,V}$ is stable and this finishes the induction.
\end{proof}

\subsection{Simultaneous symmetrization of variables and parameters}
When a multiaffine polynomial is stable, then the average over all possible permutations of its entries is also stable.  The goal of this section is to prove an extension of this result where we do simultaneous exchanges of a complex variable and a real parameter. 
The approach is to use a simultaneous partial symmetrization. For ordinary partial symmetrization of multiaffine stable polynomials see \cite[Theorem 4.20]{BBL}, \cite[Proposition 1.3(a)]{BBII} and \cite[Lemma 4.3]{Wagner}.

\begin{proposition}[Pair symmetrization]\label{prop:sym}
Let $\mathbf b=(b_1,\ldots,b_n)$ be a tuple of real parameters. Assume that the polynomial $P(\mathbf x;\mathbf b)$ in $2n$ variables satisfies
\begin{enumerate}
 \item The coefficient of $x_1\cdots x_n$ is 1.
 \item $P$ is jointly affine in each pair $(x_i,b_i)$, meaning that no
 monomial has total degree greater than one in the two variables of that pair.
 \item For all distinct $i,j$, it holds that
 \begin{equation}\label{eq:mixed}
 \partial_{x_i}\partial_{b_j}P=\partial_{b_i}\partial_{x_j}P.
 \end{equation}
 \item For every $\mathbf b\in\R_{\geq0}^n$, $P(\mathbf x;\mathbf b)$ is
 real stable in $\mathbf x$.
\end{enumerate}
Then the simultaneous symmetrization
\begin{equation}\label{eq:sym}
 P_{\mathrm{sym}}(\mathbf x;\mathbf b)=\frac1{n!}\sum_{\sigma\in S_n}
 P(\mathbf x_\sigma;\mathbf b_\sigma)
\end{equation}
is real stable in $\mathbf x$ for every $\mathbf b\in\R_{\geq0}^n$. Where for $\sigma\in S_n$, we write $\mathbf x_\sigma=(x_{\sigma(1)},\ldots,x_{\sigma(n)})$ and similarly for $\mathbf b_\sigma$.
\end{proposition}

\begin{proof}
Given $\lambda\in[0,1]$ and transposition $\tau=(i\ j)\in S_n$, denote by $T_{\tau,\lambda}$ the linear map on polynomials
$$P(\mathbf x;\mathbf b) \mapsto (1-\lambda)P(\mathbf x;\mathbf b)+\lambda P(\mathbf x_\tau;\mathbf b_\tau).$$
Recall from \cite[Lemma 3.5]{MSS4} that every uniform permutations is realizable by swaps. In other words, there exists finitely many transpositions $\tau_1,\ldots,\tau_l$ and probabilities
$\lambda_1,\ldots,\lambda_l\in[0,1]$ such that
\begin{align*}
 T_{\tau_l,\lambda_l}\circ\cdots \circ T_{\tau_1,\lambda_1}(P)
 =\frac1{n!}\sum_{\sigma\in S_n}
 P(\mathbf x_\sigma;\mathbf b_\sigma).
\end{align*}

The rest of the proof is devoted to showing that if $P$ satisfies the properties 1--4, then so does $T_{\tau,\lambda}(P)$. Notice that the desired proof follows from applying this fact $l$ times.

The fact that $T_{\tau,\lambda}$ preserves properties 1 and 2 is straightforward. Notice that Property 1 also ensures that $T_{\tau,\lambda}(P)$ is never the zero polynomial. Preservation of 3 follows from the chain rule and the fact that \eqref{eq:mixed} holds for every pair of distinct indices. 

Thus we are just left to show that $T_{\tau,\lambda}$ preserves real stability. Fixing all the variables and parameters outside the two pairs $(x_i,b_i),(x_j,b_j)$, denote by $P_{ij}(x_i,x_j:b_i,b_j):=P(\mathbf{x},\mathbf{b})$.

By properties 2 and 3 we may write 
$$
P_{ij}(x_i,x_j;b_i,b_j)=A x_i x_j+C(x_i b_j+b_i x_j)+D b_i b_j+E x_i+F x_j+G b_i+H b_j+K,
$$
where $A,C,D,E,F,G,H,K$ are polynomials in the other variables and parameters, and do not depend on $x_i,x_j,b_i,b_j$. Thus, subtracting the simultaneous exchange gives
\[
P_{ij}(x_i,x_j;b_i,b_j)-P_{ij}(x_j,x_i;b_j,b_i)=(E-F)(x_i-x_j)+(G-H)(b_i-b_j).
\]

Applying $\partial_{x_i}+\partial_{x_j}$ to this identity gives zero. In other words
\begin{equation}\label{eq:pair-derivative}
 (\partial_{x_i}+\partial_{x_j})P(\mathbf x;\mathbf b)
 =(\partial_{x_i}+\partial_{x_j})P(\mathbf x_\tau;\mathbf b_\tau)
 = A(x_i+x_j)+C(b_i+b_j)+E+F \not\equiv 0.
\end{equation}

Since both $P(\mathbf x;\mathbf b)$ and $P(\mathbf x_\tau;\mathbf b_\tau)$ are real stable in $\mathbf x$, Lemma \ref{lem:convex} allows us to conclude that 
$(1-\lambda)P(\mathbf x;\mathbf b)+\lambda P(\mathbf x_\tau;\mathbf b_\tau)$ is real stable.
\end{proof}

\section{Proof of Theorem \ref{thm:main}}\label{sec:mainproof}

Let $\beta=n+\alpha$ and fix $\mathbf a\geq0$. We will apply Proposition~\ref{prop:sym} to the polynomial 
\begin{equation}\label{eq:HP}
 P_\beta(\mathbf x;\mathbf a,\mathbf b):=
 H_{\beta,[n]}(\mathbf x-\mathbf a-\mathbf b;\mathbf a,\mathbf b).
\end{equation}

First we check that $P_\beta$ satisfies all the hypotheses.

\textbf{Property 1.} Notice that coefficient $z_1\cdots z_n$ of $H_{\beta,[n]}$ is 1, so it directly follows that the coefficient $x_1\cdots x_n$ of $P_\beta$ is 1. 

\textbf{Property 2.} By Remark \ref{rem:jointly.affine}, we know that we may express
\begin{equation}\label{eq:1}
P_\beta=(x_i-a_i-b_i)K+a_iL_a+b_iL_b= x_iK+a_i(L_a-K)+b_i(L_b-K),  
\end{equation}
where $K,L_a,L_b$ do not depend on $a_i,x_i,b_i$. In particular,  $P_\beta$ is jointly affine in $(x_i,b_i)$. 

\textbf{Property 3.} From \eqref{eq:1} above, it follows that for every $i$, each monomial has exactly one of $a_i,x_i,b_i$, thus we may write $P_\beta$ as
\begin{equation}\label{eq:2}
P_\beta = \sum_{A,B,C} c_{A,B,C} \prod_{i\in A} a_i \prod_{j\in B} b_j \prod_{k\in C} x_k
\end{equation}

where the sum runs over ordered triples $A,B,C$ of pairwise disjoint sets with union $[n]$, allowing empty sets. And $c_{A,B,C}$ denote some coefficients. To compute explicitly the coefficient, notice that for a partition $\{A,B,C\}$ with $r=|A|$, $s=|B|$, a matching that contributes to this monomial must have
every edge joining $A$ to $B$: in each edge factor $a_i b_j+a_j b_i$, exactly the orientation using $i\in A$ and one $j\in B$ can contribute. Any unmatched vertex in $A\cup B$ must contribute $-a_k$
or $-b_k$, respectively; all other vertices must contribute $x_k$.
For a matching of size $\ell$, the sign is therefore
$(-1)^\ell(-1)^{r+s-2\ell}=(-1)^{r+s+\ell}$ and its denominator is
$\fall \beta\ell$. As there are $\binom r\ell\binom s\ell\ell!$ such matchings, Eq.~\eqref{eq:CV} yields that the coefficient is 
\[
c_{A,B,C}= (-1)^{r+s}\sum_{\ell=0}^{\min(r,s)}
 \frac{(-1)^\ell\binom r\ell\binom s\ell\ell!}{\fall \beta\ell}
 =(-1)^{r+s}\mathfrak{j}_\beta^{r,s},
\]
where the last equality follows from Eqs.~\eqref{eq:J} and \eqref{eq:CV}. 

Now, for distinct $l,m$, non-vanishing monomials of
 $\partial_{x_l}\partial_{b_m}P_\beta$ must satisfy that $l\in C$ and $m\in B$. Such a term contributes 
 $$(-1)^{|A|+|B|}\mathfrak{j}_\beta^{|A|,|B|} \prod_{i\in A} a_i \prod_{j\in B\setminus\{m\}} b_j \prod_{k\in C\setminus\{l\}} x_k.$$
 Swapping $l,m$ we can construct $B'=(B\setminus\{m\})\cup\{l\}$ and $C'=(C\setminus\{l\})\cup\{m\}$. Then the term associated to $\{A,B',C'\}$ contributes precisely the same amount to $\partial_{b_l}\partial_{x_m}P_\beta$. This gives a
 bijection between contributing terms, proving \eqref{eq:mixed}.

\textbf{Property 4.}  Theorem~\ref{thm:Hstable} asserts that $H_{\beta,[n]}$  is real stable for all $\mathbf a,\mathbf b\in\R_{\geq0}^n$. Since $z_{i}=x_i-a_i-b_i \in \hh$ if and only if $x_i\in \hh$, we directly conclude that $P_\beta$ is real stable in $\mathbf x$.\\

Since $P_\beta$ satisfies all the properties, applying Proposition~\ref{prop:sym} and identifying all $x_i$ with $x$ we get that the polynomial
$$\frac1{n!}\sum_{\sigma\in S_n}
 P_\beta(x,\ldots,x;\mathbf a,\mathbf b_\sigma)$$
is real rooted. Now, we will check that this is actually $p\boxplus_n^\alpha q$. 

Using Equation \eqref{eq:2}, the partitions $\{A, B, C\}$ that contribute to the coefficients of $x^{n-k}$ are those with $|C|=n-k$. If the partition satisfies that $|A|=r$, $|B|=s$ with $k=r+s$, then summing over all permutation, it contributes
$$\frac1{n!}\sum_{\sigma\in S_n} x^{n-k} (-1)^k \mathfrak{j}_\beta^{r,s} \prod_{i\in A} a_i \prod_{j\in B} b_{\sigma(j)}$$

Summing over all partitions with $|A|=r$, $|B|=s$ and $r+s=k$ we get that the coefficient of $x^{n-k}$ is
\begin{align*}
 &\sum_{r+s=k}\frac{(-1)^{k}\mathfrak{j}_\beta^{r,s}}{n!} \sum_{\substack{|A|=r,|B|=s\\A\cap B=\varnothing}} \left(  \prod_{i\in A} a_i\right) \sum_{\sigma\in S_n} \prod_{j\in B} b_{\sigma(j)}\\
 &=(-1)^{k}\sum_{r+s=k} \mathfrak{j}_\beta^{r,s}
 \sfe_r(\mathbf a) \sfe_s(\mathbf b) \frac{1}{n!}\binom{n-r}{s}
 s!(n-s)!\\
 &=(-1)^{k}\sum_{r+s=k} \mathfrak{j}_\beta^{r,s}\mathfrak{j}_n^{r,s} \sfe_r(\mathbf a)\sfe_s(\mathbf b).
\end{align*}
This is precisely the coefficient of $p\rect q$, which means it is real-rooted. Finally since $\mathfrak{j}_\beta^{r,s}\mathfrak{j}_n^{r,s} \sfe_r(\mathbf a)\sfe_s(\mathbf b)$ is always non-negative, for any negative number $\lambda<0$ we get that
$$(-1)^n p\rect q(\lambda)=\sum_{k=0}^n (-\lambda)^{n-k} \sum_{r+s=k} \mathfrak{j}_\beta^{r,s}\mathfrak{j}_n^{r,s} \sfe_r(\mathbf a)\sfe_s(\mathbf b) >0,$$
so $\lambda$ cannot be a root. We conclude that $p\rect q\in\Pp_n(\R_{\geq0})$. \qed

\section*{Acknowledgments}
AI assisted in all the proofs for this note. The AI suggested proofs where simplified and checked for mathematical correctness by the author. This final version was fully written by the author.


\begin{thebibliography}{MSS22}
\small
\setlength{\itemsep}{2pt}

\bibitem[BBL09]{BBL}
J. Borcea, P. Br\"and\'en and T. M. Liggett,
\emph{Negative dependence and the geometry of polynomials},
J. Amer. Math. Soc. \textbf{22} (2009), 521--567.
\href{https://doi.org/10.1090/S0894-0347-08-00618-8}{DOI:10.1090/S0894-0347-08-00618-8}.

\bibitem[BB09]{BBII}
J. Borcea and P. Br\"and\'en,
\emph{The Lee--Yang and P\'olya--Schur programs. II. Theory of stable
polynomials and applications}, Comm. Pure Appl. Math. \textbf{62} (2009),
1595--1631.
\href{https://doi.org/10.1002/cpa.20295}{DOI:10.1002/cpa.20295}.


\bibitem[Cam26]{Campbell2026}
A. Campbell,
\emph{Free infinite divisibility, fractional convolution powers,
and Appell polynomials},
Doc. Math. (2026), published online first.
\href{https://doi.org/10.4171/DM/1071}{Journal}

\bibitem[CJ26]{CJ}
A. Campbell and J. Jalowy,
\emph{P\'olya--Schur problems and free probability},
preprint, 2026, \href{https://arxiv.org/abs/2605.31356}{arXiv:2605.31356}.

\bibitem[COR24]{COR2024}
A. Campbell, S. O'Rourke, and D. Renfrew,
\emph{Universality for roots of derivatives of entire functions
via finite free probability},
preprint (2024; revised 2026).
\href{https://arxiv.org/abs/2410.06403}{arXiv:2410.06403}.

\bibitem[CMP25]{CMP}
J. Campbell, R. Morales and D. Perales,
\emph{Even hypergeometric polynomials and finite free commutators},
SIGMA \textbf{21} (2025), 108, 33 pp.
\href{https://doi.org/10.3842/SIGMA.2025.108}{DOI:10.3842/SIGMA.2025.108}.

\bibitem[Cue26]{Cuenca2026}
C. Cuenca,
\emph{Cumulants in rectangular finite free probability and
beta-deformed singular values},
Trans. Amer. Math. Soc. (2026), published online.
\href{https://doi.org/10.1090/tran/9795}{DOI:10.1090/tran/9795}.

\bibitem[CM26]{CM2026}
C. Cuenca and C. McSwiggen,
\emph{The rectangular finite free heat flow},
preprint (2026).
\href{https://arxiv.org/abs/2606.06859}{arXiv:2606.06859}.

\bibitem[Gri23]{GribinskiTalk}
A. Gribinski, \emph{Rectangular finite free probability theory},
online talk at the UC Berkeley Probabilistic Operator Algebra Seminar,
April 24, 2023.


\bibitem[Gri24]{Gribinski2024}
A. Gribinski,
\emph{A theory of singular values for finite free probability},
J. Theoret. Probab. \textbf{37} (2024), 1257--1298.
\href{https://doi.org/10.1007/s10959-023-01295-0}{DOI:10.1007/s10959-023-01295-0}.


\bibitem[GM22]{GM}
A. Gribinski and A. W. Marcus, \emph{A rectangular additive convolution for
polynomials}, Combin. Theory \textbf{2} (2022), no.~1, Article 16, 42 pp.
\href{https://doi.org/10.5070/C62156888}{DOI:10.5070/C62156888}.

\bibitem[GM21]{GM2021}
A. Gribinski and A.~W. Marcus,
\emph{Existence and polynomial time construction of biregular,
bipartite Ramanujan graphs of all degrees},
preprint (2021).
\href{https://arxiv.org/abs/2108.02534}{arXiv:2108.02534}.

\bibitem[HL72]{HL}
O. J. Heilmann and E. H. Lieb, \emph{Theory of monomer-dimer systems},
Comm. Math. Phys. \textbf{25} (1972), 190--232.
\href{https://doi.org/10.1007/BF01877590}{DOI:10.1007/BF01877590}.


\bibitem[LR19]{LR}
J. D. Leake and N. R. Ryder,
\emph{Generalizations of the matching polynomial to the multivariate
independence polynomial}, Algebraic Combinatorics \textbf{2} (2019),
no.~5, 781--802.
\href{https://doi.org/10.5802/alco.63}{DOI:10.5802/alco.63}.

\bibitem[MMP24]{MMP}
A. Mart\'{i}nez-Finkelshtein, R. Morales and D. Perales,
\emph{Real roots of hypergeometric polynomials via finite free convolution},
Int. Math. Res. Not. IMRN \textbf{2024} (2024), no.~16, 11642--11687.
\href{https://doi.org/10.1093/imrn/rnae120}{DOI:10.1093/imrn/rnae120}.

\bibitem[MSS22]{MSS}
A. W. Marcus, D. A. Spielman and N. Srivastava,
\emph{Finite free convolutions of polynomials},
Probab. Theory Related Fields \textbf{182} (2022), 807--848.
\href{https://doi.org/10.1007/s00440-021-01105-w}{DOI:10.1007/s00440-021-01105-w}.

\bibitem[MSS18]{MSS4}
A. W. Marcus, D. A. Spielman and N. Srivastava,
\emph{Interlacing families IV: Bipartite Ramanujan graphs of all sizes},
SIAM J. Comput. \textbf{47} (2018), 2488--2509.
\href{https://doi.org/10.1137/16M106176X}{DOI:10.1137/16M106176X}.

\bibitem[MW26]{MW2026}
J. Mao and L. Wang,
\emph{The Narayana transformation},
preprint (2026).
\href{https://arxiv.org/abs/2607.01572}{arXiv:2607.01572}.

\bibitem[DLMF]{DLMF}
\emph{NIST Digital Library of Mathematical
Functions}, National Institute of Standards and Technology.
\href{https://dlmf.nist.gov/15.4}{Section 15.4}.


\bibitem[Wag11]{Wagner}
D. G. Wagner, \emph{Multivariate stable polynomials: theory and applications},
Bull. Amer. Math. Soc. \textbf{48} (2011), 53--84.
\href{https://doi.org/10.1090/S0273-0979-2010-01321-5}{DOI:10.1090/S0273-0979-2010-01321-5}.

\bibitem[Xu26]{Xu2026}
J. Xu,
\emph{Rectangular matrix additions in low and high temperatures},
SIGMA \textbf{22} (2026), 053, 51 pp.
\href{https://doi.org/10.3842/SIGMA.2026.053}{DOI:10.3842/SIGMA.2026.053}.


\end{thebibliography}
\end{document}